\documentclass[11pt]{amsart}
\usepackage{amsmath,amssymb,mathtools}
\usepackage{tikz}
\usetikzlibrary{positioning,arrows.meta}
\usepackage[hidelinks]{hyperref}
\hypersetup{pdftitle={Optimal embeddings of finite-dimensional Rosenthal spaces}, pdfauthor={Daniel M. Pellegrino and Eduardo V. Teixeira}}
\numberwithin{equation}{section}
\allowdisplaybreaks[2]
\newtheorem{maintheorem}{Theorem}

\newtheorem{lemma}{Lemma}[section]
\newtheorem{corollary}[lemma]{Corollary}

\newcommand{\R}{\mathbb R}
\newcommand{\C}{\mathbb C}
\newcommand{\norm}[1]{\lVert#1\rVert}
\title[Optimal embeddings of Rosenthal spaces]{Optimal embeddings of finite-dimensional Rosenthal spaces}
\author{Daniel M. Pellegrino}
\address{Departamento de Matem\'atica, Universidade Federal da Para\'iba, Campus I, 58051-900 Jo\~ao Pessoa, PB, Brazil}
\email{daniel.pellegrino@academico.ufpb.br}
\author{Eduardo V. Teixeira}
\address{Department of Mathematics, Oklahoma State University, Stillwater, OK 74078, USA}
\email{eduardo.teixeira@okstate.edu}
\date{December 28, 2026}
\newcommand{\E}{\mathbb E}
\newcommand{\Prob}{\mathbb P}
\newcommand{\eps}{\varepsilon}
\newcommand{\one}{\mathbf 1}
\begin{document}
\begin{abstract}
We settle the embedding problem left open by Johnson and Schechtman (2004) for symmetric Rosenthal spaces. For $p>2$, a positive integer $n$, and a weight $0\le w\le1$, let $X_{p,w}^n$ be $\mathbb R^n$ or $\mathbb C^n$ with the norm $x\mapsto\max\{\|x\|_p,w\|x\|_2\}$. We show that there is a constant $D_p$, depending only on $p$, such that for every $D\ge D_p$ the least $N$ for which $X_{p,w}^n$ embeds linearly into $\ell_p^N$ with distortion at most $D$ is of order $\min\{n^{p/2},n+w^{2p}n^{p-1}\}$, with comparison constants depending only on $p$ and $D$. Moreover, we determine the infimum of the admissible constants $D_p$, which is $2^{1/p}$. At this critical distortion a further phenomenon occurs. All these spaces still admit such an embedding, but the least possible $N$ can be of strictly larger order than the one given above. We also extend the dimension estimates to arbitrary weights.
\end{abstract}
\maketitle

\section{Introduction}

Let $2<p<\infty$ and let $L_p=L_p(\Omega,\Sigma,\mu;\mathbb K)$, where $(\Omega,\Sigma,\mu)$ is a measure space and $\mathbb K$ is either $\R$ or $\C$. All embeddings are linear. The distortion of an embedding $T:E\to F$ between normed spaces is $\norm{T}\norm{T^{-1}}$, where $T^{-1}:T(E)\to E$.

A classical problem is to determine the least $N$ for which a given $n$-dimensional subspace $E$ of $L_p$ embeds into $\ell_p^N$ with prescribed distortion \cite{BLM,JS}. In the real case, Bourgain, Lindenstrauss and Milman \cite[Theorem~7.3]{BLM} obtained $N\le C_{p,\varepsilon}n^{p/2}\log n$ with distortion at most $1+\varepsilon$ for $n\ge2$ and $0<\varepsilon<1/2$. The logarithmic factor was removed by Schechtman \cite{Sc11} when $p$ is an even integer. In \cite{PTdiscretization} we obtained $N\le C_{p,\varepsilon}n^{p/2}$ for all $p>2$ over both scalar fields. Dai and Kosov \cite[Corollary~1.2]{DK} also obtained this estimate by discretizing the norm.

The order $n^{p/2}$ is already necessary for $\ell_2^n$ \cite{BDGJN} (see also \cite[Example~3.1(ii)]{FLM}).

Johnson and Schechtman \cite{JS} studied this problem for symmetric Rosenthal spaces. For $0\le w\le1$, denote by $X_{p,w}^n(\mathbb K)$ the space $\mathbb K^n$ with the norm
\[
 \norm{x}_{X_{p,w}^n}=\max\{\norm{x}_p,w\norm{x}_2\}.
\]
Rosenthal's results on independent random variables \cite{Ros} imply that the real spaces $X_{p,w}^n(\R)$ embed in $L_p(0,1)$ with distortion bounded in terms of $p$ alone.

For a finite-dimensional normed space $E$ over $\mathbb K$ and $D\ge1$, put
\[
 m(E,D)=\min\{N\in\mathbb N:E\text{ embeds in }\ell_p^N(\mathbb K)\text{ with distortion }\le D\},
\]
with the convention that $\min\varnothing=\infty$. Throughout, $n$ is a positive integer. For nonnegative quantities $A,B$, we write $A\lesssim_p B$ if $A\le C_p B$ for some positive constant depending only on $p$, and $A\asymp_p B$ if $A\lesssim_p B$ and $B\lesssim_p A$. We write $A\gtrsim_p B$ if $B\lesssim_p A$. Other subscripts indicate the corresponding dependence. The notation $O_p(B)$ denotes a quantity whose absolute value is $\lesssim_p B$; when there is no subscript the constant in a comparison is absolute.

Embedding estimates for these spaces go back to Schechtman \cite{Sc87}. Using a method of Bennett, Dor, Goodman, Johnson and Newman \cite{BDGJN}, Johnson and Schechtman \cite[Proposition~2]{JS} proved that, for each fixed $D\ge1$,
\begin{equation}\label{eq:jslower}
 m_p^{\R}(n,w;D)\coloneqq m(X_{p,w}^n(\R),D)\ge c_{p,D}\min\{w^{2p}n^{p-1},n^{p/2}\}.
\end{equation}
In the discussion before Proposition~3 of \cite{JS}, Johnson and Schechtman left open whether the lower bound in \eqref{eq:jslower}, together with $N\ge n$, gives the correct order of the least $N$ uniformly in $n$ and $w$ for some distortion depending only on $p$.

We answer this question affirmatively over both scalar fields and obtain a more general estimate in which each coordinate has its own weight $w_i\in[0,1]$. After a permutation we may assume that $1\ge w_1\ge\cdots\ge w_n\ge0$. Define $W:\mathbb K^n\to\mathbb K^n$ by $Wx=(w_ix_i)_{i=1}^n$. Let $X$ and $Y$ denote $\mathbb K^n$ equipped with the respective norms
\[
 \norm{x}_X=\max\{\norm{x}_p,\norm{Wx}_2\},\qquad
 \norm{x}_Y=\big(\norm{x}_p^p+\norm{Wx}_2^p\big)^{1/p}.
\]
The norm of $X$ is the classical Rosenthal norm. When $w_1=\cdots=w_n=w$, we have $X=X_{p,w}^n(\mathbb K)$.

Put $q=p/2$, $p'=p/(p-1)$ and $\alpha=1/2-1/p$. For $D\ge1$ define
\[
 F_D=n+\min_{0\le k\le n}\left\{
 \frac{k^q}{D^p}+\frac{1}{D^{2p}}
 \left(\sum_{i>k}w_i^{2p'}\right)^{p-1}\right\},
\]
where the minimum is over integers.

\newpage
\begin{maintheorem}\label{thm:weights}
For either scalar field and every fixed $D>2^{1/p}$, uniformly in $n\ge1$ and $0\le w\le1$,
\begin{equation}\label{eq:main}
 m_p^{\mathbb K}(n,w;D)\coloneqq m(X_{p,w}^n(\mathbb K),D)\asymp_{p,D}\min\{n^{p/2},n+w^{2p}n^{p-1}\}.
\end{equation}
The lower bound holds for every $D\ge1$.

More generally, for $E\in\{X,Y\}$ and $D\ge1$ we have $m(E,D)\gtrsim_p F_D$. For every $\eps>0$,
\begin{align*}
 m(X,D)&\asymp_{p,\eps} F_D &&(D\ge 2^{1/p}+\eps),\\
 m(Y,D)&\asymp_{p,\eps} F_D &&(D\ge 1+\eps).
\end{align*}
\end{maintheorem}

The next theorem shows that the threshold $2^{1/p}$ in \eqref{eq:main} is optimal. At this critical distortion every $X_{p,w}^n$ still embeds into some $\ell_p^N$, but the least such $N$ can grow faster than the right-hand side of \eqref{eq:main}.

\begin{maintheorem}\label{thm:endpoint}
The least distortion at which every Rosenthal space $X$ with arbitrary weights in $[0,1]$ embeds into some finite $\ell_p^N$ is $D_*=2^{1/p}$. For each $1\le D<D_*$ there are $n$ and $w\in[0,1]$ such that
\[
 m_p^{\mathbb K}(n,w;D)=\infty.
\]
Over either scalar field, for infinitely many positive integers $n$ there exists a weight $w_n\in[0,1]$ such that
$$
 m\big(X_{p,w_n}^n,(2+\eta)^{1/p}\big)\gtrsim_p
 \frac{m(X_{p,w_n}^n,2)}{\eta+n^{-(p-2)/(p+6)}}\qquad(0\le\eta\le1).
$$
In particular, along this sequence of dimensions, the ratio at the critical distortion satisfies
\[
 \frac{m(X_{p,w_n}^n,2^{1/p})}{m(X_{p,w_n}^n,2)}
 \gtrsim_p n^{\frac{p-2}{p+6}}\longrightarrow\infty.
\]
\end{maintheorem}

\newpage
\subsection*{Structure of the proofs}

The lower bound in Theorem A is proved directly in Section 2. The upper bound uses the approximation of Gaussian $L_p$ norms on a finite probability space (Lemma~\ref{sample}).

\begin{center}
\begin{tikzpicture}[x=1cm,y=1cm, every node/.style={draw,rectangle,align=center,font=\small,inner sep=5pt,minimum height=1cm}, >={Stealth[length=2mm]}, semithick]
\node (mac) at (0,0) {Lemma~\ref{lem:mac}\\Maclaurin inequality};
\node (inc) at (-2.8,-1.65) {Lemma~\ref{lem:incidence}\\Counting estimate};
\node (small) at (2.8,-1.65) {Lemma~\ref{lem:small}\\Small terms};
\node (ranks) at (-2.8,-3.3) {Lemma~\ref{lem:ranks}\\Rearrangement};
\node (tail) at (-2.8,-4.95) {Lemma~\ref{lem:tail}\\Distribution estimate};
\node (gauss) at (2.8,-4.95) {Lemma~\ref{gauss}\\Gaussian approximation};
\node (sample) at (0,-6.6) {Lemma~\ref{sample}\\$L_p$ approximation};
\node (upper) at (0,-8.25) {Section 5\\Upper bound};
\node (lower) at (-3.8,-8.25) {Section 2\\Lower bound};
\node (sym) at (3.8,-8.25) {Lemma~\ref{lem:sym}\\Equal weights};
\node (a) at (0,-9.9) {Theorem A};
\node (b) at (-2.8,-11.55) {Theorem B\\Dimension estimate};
\node (cor) at (2.8,-11.55) {Sections 6 and 8\\Consequences};
\draw[->] (mac) -- (inc); \draw[->] (mac) -- (small);
\draw[->] (inc) -- (ranks); \draw[->] (ranks) -- (tail); \draw[->] (small) -- (tail);
\draw[->] (tail) -- (sample); \draw[->] (gauss) -- (sample);
\draw[->] (sample) -- (upper); \draw[->] (upper) -- (a); \draw[->] (lower) -- (a); \draw[->] (sym) -- (a);
\draw[->] (a) -- (b); \draw[->] (a) -- (cor);
\end{tikzpicture}
\end{center}

The existence of embeddings at the critical distortion in Theorem B is proved separately in Section 7.1.

\section{Proof of Theorem~\ref{thm:weights}: lower bound}

For equal weights over the real field, the lower bound is due to Johnson and Schechtman \cite[Proposition~2]{JS}. We adapt their argument, based on \cite{BDGJN}, to arbitrary weights.

Let $T:X\to\ell_p^N(\mathbb K)$ be a linear embedding of distortion at most $D$. After rescaling, 
\[
 \norm{x}_X/D\le\norm{Tx}_p\le\norm{x}_X\qquad(x\in X).
\]
Write $T=(a_{si})_{1\le s\le N,\,1\le i\le n}$ in the canonical bases. For $z=(z_i)_{i=1}^n\in[0,\infty)^n$, put
\[
 S_s=\sum_{i=1}^n|a_{si}|^2z_i\quad(1\le s\le N),
 \qquad H=\max_{1\le i\le n}w_i^2z_i.
\]
Fix $s$ and set $u=(\overline{a_{si}}z_i)_{i=1}^n$. Then $|(Tu)_s|=S_s$ and
\[
 \norm{Wu}_2^2=\sum_{i=1}^n(w_i^2z_i)|a_{si}|^2z_i\le HS_s.
\]
Since $\norm{Tu}_p\le\norm{u}_X$,
$$
 S_s\le\max\left\{\Big(\sum_i|a_{si}|^p z_i^p\Big)^{1/p},\sqrt{H S_s}\right\}.
$$
If $S_s>H$, then $\sqrt{HS_s}<S_s$, so $S_s^p\le\sum_i|a_{si}|^p z_i^p$. If $S_s\le H$, then $S_s^q\le H^q$. In either case,
$$
 S_s^q\le \Big(\sum_i|a_{si}|^p z_i^p\Big)^{1/2}+H^q.
$$
Let $\epsilon_1,\ldots,\epsilon_n$ be independent random variables taking the values $1$ and $-1$ with probability $1/2$ each. Applying the lower estimate for $T$ to $(\epsilon_i\sqrt{z_i})_{i=1}^n$ and then Khintchine's inequality \cite{Kh} to the rows of $T$, we obtain
$$
 D^{-p}\Big(\sum_i w_i^2z_i\Big)^q
 \le \E\sum_s\Big|\sum_i a_{si}\epsilon_i\sqrt{z_i}\Big|^p
 \lesssim_p\sum_s S_s^q.
$$
For the $i$th canonical vector $e_i$ of $\mathbb K^n$ we have $\norm{e_i}_X=1$. Hence $\sum_s|a_{si}|^p=\norm{Te_i}_p^p\le1$ for each $i$. By Cauchy--Schwarz,
\begin{align*}
 \sum_s S_s^q
 &\le \sum_s\Big(\sum_i|a_{si}|^p z_i^p\Big)^{1/2}+NH^q\\
 &\le \sqrt N\Big(\sum_i z_i^p\sum_s |a_{si}|^p\Big)^{1/2}+NH^q\\
 &\le \sqrt N\,\norm{z}_p^q+NH^q .
\end{align*}
Taking the $q$th root, using $1/q=2/p<1$ and $(a+b)^{1/q}\le a^{1/q}+b^{1/q}$ for $a,b\ge0$, gives, for some $C_p\ge1$,
\begin{equation}\label{row}
 \sum_i w_i^2z_i\le C_pD^2\big(N^{1/p}\norm{z}_p+N^{2/p}H\big).
\end{equation}
Choose $k=\min\{n,\lceil 2C_pD^2N^{2/p}\rceil\}$. Since $D\ge1$ and $N\ge1$,
$$
 k\le (2C_p+1)D^2N^{2/p},\qquad k^q/D^p\lesssim_p N.
$$
If $k<n$ and $b=w_{k+1}^{2p'}>0$, choose
$$
 z_i=b/w_i^2\quad(i\le k),\qquad z_i=w_i^{2/(p-1)}\quad(i>k).
$$
For $i\le k$ we have $w_i^{2p'}\ge b$, so $z_i^p=b^p/w_i^{2p}\le b$. For $i>k$, $z_i^p=w_i^{2p'}=w_i^2z_i\le b$. Thus $H=b$ and
$$
 \norm{z}_p^p\le L:=\sum_i w_i^2z_i=kb+\sum_{i>k}w_i^{2p'}.
$$
Since $k<n$, $k\ge 2C_pD^2N^{2/p}$, so $C_pD^2N^{2/p}H\le kb/2\le L/2$. Subtracting this term in \eqref{row} and using $\norm{z}_p^p\le L$ gives
$$
 L/2\le C_pD^2N^{1/p}L^{1/p},\qquad L^{p-1}\le (2C_p)^pD^{2p}N.
$$
If $k=n$, the tail sum is empty. If $k<n$ and $w_{k+1}=0$, all its terms vanish. In all cases $k^q/D^p+D^{-2p}(\sum_{i>k}w_i^{2p'})^{p-1}\lesssim_p N$. Since $N\ge n$ by injectivity, $F_D\lesssim_p N$. As this holds for every admissible $N$, we obtain $m(X,D)\gtrsim_p F_D$.

For $a\ge1$, each term in the expression defining $F_{aD}$ is at least $a^{-2p}$ times the corresponding term for $F_D$. Hence $F_{aD}\ge a^{-2p}F_D$. The inequalities $\norm{x}_X\le\norm{x}_Y\le2^{1/p}\norm{x}_X$ give
\[
 m(Y,D)\ge m(X,2^{1/p}D)\gtrsim_p F_{2^{1/p}D}\ge 2^{-2}F_D.
\]

\section{Technical lemmas: estimates for random sums}

We seek a finite probability space on which the $L_p$ norm of a sum of functions approximates that of the corresponding Gaussian variable. The number of points needed depends on the sizes of the domains of the functions.

For a positive integer $\ell$, equip $[\ell]=\{1,\ldots,\ell\}$ with normalized counting measure. Thus $\norm{f}_{L_r([\ell])}^r=\ell^{-1}\sum_{i=1}^\ell |f(i)|^r$ for $1\le r<\infty$. For positive integers $J,\ell_1,\ldots,\ell_J$ and functions $g_j:[\ell_j]\to\mathbb K$, put $g=(g_j)_{j=1}^J$. Unless otherwise indicated, sums in $j$ run from $1$ to $J$. Define $P=P(g)$, $V=V(g)$ and $U(g)$ by
$$
 P=\sum_j\norm{g_j}_{L_p([\ell_j])}^p,\qquad V=\sum_j\norm{g_j}_{L_2([\ell_j])}^2,\qquad
 U(g)=\max\{P^{1/p},V^{1/2}\}.
$$
Let $\Theta=\{1,-1\}$ over $\R$ and $\Theta=\{1,-1,i,-i\}$ over $\C$.

Let $M$ be a positive integer and suppose that $\ell_1\ge\cdots\ge \ell_J$ are divisors of $M$ satisfying
\begin{equation}\label{budget}
 \sum_j(\ell_j/M)^{1/(p-1)}\le c
\end{equation}
for some $0<c\le1$.

For each $j$, choose a map $\pi_j:[M]\to[\ell_j]$ uniformly among those satisfying $|\pi_j^{-1}(i)|=M/\ell_j$ for every $i\in[\ell_j]$. Choose each $\sigma_{sj}$ uniformly from $\Theta$. All maps and scalars are mutually independent. Consider the random linear operator
\[
 T:\prod_{j=1}^J L_p([\ell_j];\mathbb K)\longrightarrow L_p([M];\mathbb K),
 \qquad Tg(s)=\sum_{j=1}^J\sigma_{sj}g_j(\pi_j(s)).
\]
For a fixed family $g$ and $s\in[M]$, the $s$th row is the vector
\[
 \big(\sigma_{sj}g_j(\pi_j(s))\big)_{j=1}^J.
\] Write $\one_A$ for the indicator function of $A$ and put
\[
 \gamma=\frac12\left(\frac1p+\frac12\right).
\]
Here and below, a dyadic integer means $2^a$ with $a=0,1,\ldots$.

\begin{lemma}\label{lem:mac}
For $1\le j\le J$, $I\subseteq[M]$ with $|I|=h$, and $f:[\ell_j]\to[0,\infty)$,
\begin{equation}\label{mac}
 \E\prod_{s\in I}f(\pi_j(s))\le
 \left(\frac1{\ell_j}\sum_{i=1}^{\ell_j}f(i)\right)^h.
\end{equation}
\end{lemma}
\begin{proof}
The case $h=0$ is immediate. Let $1\le h\le M$ and let $b_1,\ldots,b_M$ be a list in which each value $f(i)$, $i\in[\ell_j]$, occurs $M/\ell_j$ times (with multiplicities). A uniform permutation of this list realizes the distribution of $(f(\pi_j(s)))_{s=1}^M$. Consequently, the positions selected by $I$ form a uniform $h$-element subset of $[M]$, and
\[
 \E\prod_{s\in I}f(\pi_j(s))
 =\binom{M}{h}^{-1}\sum_{1\le i_1<\cdots<i_h\le M}b_{i_1}\cdots b_{i_h}.
\]
Maclaurin's inequality \cite[Theorem~52]{HLP} (see also Hoeffding \cite[Theorem~4]{Hoeffding} for the related convex comparison for sums of elements chosen without repetition from a finite population) bounds this elementary symmetric mean by
\[
 \left(\frac1M\sum_{i=1}^M b_i\right)^h
 =\left(\frac1{\ell_j}\sum_{i=1}^{\ell_j}f(i)\right)^h,
\]
which proves \eqref{mac}.
\end{proof}

\begin{lemma}\label{lem:incidence}
For sets $A_j\subseteq[\ell_j]$ put $\mu=\sum_j|A_j|/\ell_j$. There are constants $C=C_p$ and $r_0=r_0(p)\ge2$ such that, with probability at least $7/8$, for every dyadic $r\ge r_0$ and every family $(A_j)_{j=1}^J$ with $\mu\le r^{2\gamma}$,
\begin{equation}\label{inc}
 \#\{s:\#\{j:\pi_j(s)\in A_j\}\ge r\}
 \le C\left(\frac{M\mu}{r^{p+1}}+\frac1r\sum_{j>r/2}|A_j|\right).
\end{equation}
\end{lemma}
\begin{proof}
If \eqref{inc} fails and the set on its left has cardinality $h\ge1$, then each of those rows has at least $r/2$ indices $j>r/2$ for which $\pi_j(s)\in A_j$. Moreover,
\[
 \sum_{j>r/2}|A_j|\le\frac{rh}{C},\qquad
 \sum_{j>r/2}\frac{|A_j|}{\ell_j}\le u,
 \quad u=\min\left\{r^{2\gamma},\frac{hr^{p+1}}{CM}\right\}.
\]
Fix the sets $A_j$ for $j>r/2$ and put $a_j=|A_j|/\ell_j$. Choose
\[
 I\subseteq[M],\qquad |I|=h,
\]
and, for each $s\in I$, choose
\[
 J_s\subseteq\{j\in[J]:j>r/2\},\qquad |J_s|=r/2.
\]
These choices specify the event
\[
 \mathcal A=\bigcap_{s\in I}\bigcap_{j\in J_s}\{\pi_j(s)\in A_j\}.
\]
By independence of the maps $\pi_j$ and \eqref{mac},
$$
 \Prob(\mathcal A)\le
 \prod_{j>r/2}a_j^{|\{s\in I:j\in J_s\}|}
 =\prod_{s\in I}\prod_{j\in J_s}a_j.
$$
Each product of $r/2$ distinct factors occurs $(r/2)!$ times in the expansion of $(\sum_{j>r/2}a_j)^{r/2}$. Summing over all choices of the $J_s$ and using $m!\ge(m/e)^m$ with $m=r/2$ gives
$$
 \left(\frac{(\sum_{j>r/2}a_j)^{r/2}}{(r/2)!}\right)^h
 \le (2eu/r)^{rh/2}.
$$
By \eqref{budget}, $\sum \ell_j\le M$. A family of sets on the lists $j>r/2$ with total cardinality $a$ is a subset of size $a$ of the disjoint union of these lists. Thus there are at most $\binom Ma$ such families. Taking a union bound over them and the $h$ rows gives
\begin{equation}\label{eq:union}
 \binom Mh(2eu/r)^{rh/2}\sum_{a\le rh/C}\binom Ma
 \le (er^{p+1}/u)^h(2eu/r)^{rh/2}(er^p/u)^{rh/C}.
\end{equation}
Indeed, $u\le hr^{p+1}/(CM)$ and $C\ge1$, so
$\binom Mh\le(eM/h)^h\le(er^{p+1}/u)^h$.
To estimate the sum in \eqref{eq:union}, set $v=u/r^p\le1$ and use
$$
 \sum_{a\le rh/C}\binom Ma\le v^{-rh/C}(1+v)^M
 \le (er^p/u)^{rh/C},
$$
since $Mv\le rh/C$. Put $d=\log(r/u)\ge(1-2\gamma)\log r$. Denote the right-hand side of \eqref{eq:union} by $B$. Then
\begin{align*}
 \frac{\log B}{rh d}
 &=-\frac12+\frac{1}{C}\left(1+\frac{(p-1)\log r}{d}\right)\\
 &\quad+\frac{1+p\log r+d}{rd}+\frac{\log(2e)}{2d}+\frac1{Cd}.
\end{align*}
Choose $C=C_p$ so large that
\[
 \frac1C\left(1+\frac{p-1}{1-2\gamma}\right)\le\frac18.
\]
Since $d\ge(1-2\gamma)\log r$, the second term on the first line is at most $1/8$, and the sum of the three terms on the second line is at most $1/8$ for all sufficiently large $r$. Thus $\log B\le-rhd/4$. This bounds the probability by $\exp(-c_p rh\log r)$. Summing over $h\ge1$ and $r\ge r_0$ proves \eqref{inc} upon increasing $r_0$.
\end{proof}

\begin{lemma}\label{lem:ranks}
Let $U(g)\le1$. For each $s\in[M]$, let
\[
 z_1(s)\ge z_2(s)\ge\cdots\ge z_J(s)
\]
be the decreasing rearrangement of the moduli of the entries in row $s$, and set $z_r(s)=0$ for $r>J$. For dyadic $r\ge1$ put
\[
 Y_r(s)=z_r(s)\one_{\{z_r(s)\ge r^{-\gamma}\}},
 \qquad E_g(s)=\sum_{r\ \mathrm{dyadic}} rY_r(s).
\]
With probability at least $7/8$, simultaneously for all such $g$,
\[
 \norm{E_g}_{L_p([M])}\lesssim_p P(g)^{1/p}.
\]
\end{lemma}
\begin{proof}
Work on the event of Lemma~\ref{lem:incidence}, with $r_0$ as in that lemma. Put $P_j=\norm{g_j}_{L_p}^p$. For $t>0$ and dyadic $r\ge r_0$, apply \eqref{inc} to the sets $A_j=\{i\in[\ell_j]:|g_j(i)|\ge\max\{t,r^{-\gamma}\}\}$. We have
$$
 \sum_j\frac{|A_j|}{\ell_j}\le r^{2\gamma}\sum_j\norm{g_j}_{L_2}^2=r^{2\gamma}V\le r^{2\gamma}.
$$
The proportion of rows with $Y_r(s)\ge t$ is the count on the left of \eqref{inc} divided by $M$. For each $j$,
\[
 \int_0^\infty pt^{p-1}\frac{|A_j|}{\ell_j}\,dt
 =\frac1{\ell_j}\sum_{\substack{i\in[\ell_j]\\ |g_j(i)|\ge r^{-\gamma}}}|g_j(i)|^p
 \le P_j.
\]
Integrating \eqref{inc} against $pt^{p-1}\,dt/M$ therefore gives
\begin{equation}\label{eq:rank}
 \norm{Y_r}_{L_p}^p\lesssim_p r^{-p-1}P+
 r^{-1}\sum_{j>r/2}(\ell_j/M)P_j .
\end{equation}
For dyadic $r<r_0$, the same estimate follows with a constant depending only on $p$, since
\[
 \norm{Y_r}_{L_p}^p
 \le\frac1M\sum_{s=1}^M\sum_{j=1}^J|g_j(\pi_j(s))|^p=P.
\]
By Minkowski's inequality and \eqref{eq:rank} (all sums in $r$ are dyadic),
$$
 \norm{E_g}_{L_p}\le\sum_r r\norm{Y_r}_{L_p}\lesssim_p P^{1/p}\sum_r r^{-1/p}
 +\sum_r r^{1/p'}\Big(\sum_{j>r/2}(\ell_j/M)P_j\Big)^{1/p}.
$$
The first sum is a convergent geometric series. For the second, partition $[J]$ into the nonempty sets
\[
 I_b=(b/2,b]\cap[J],\qquad L_b=\max_{j\in I_b}\ell_j
 \qquad(b\ \text{dyadic}).
\]
If $j\in I_b$ and $j>r/2$, then $r\le b$. Using the subadditivity of the power $1/p$ and summing the geometric series in $r$, we obtain
\begin{align*}
 \sum_r r^{1/p'}\Big(\sum_{j>r/2}\frac{\ell_j}M P_j\Big)^{1/p}
 &\le\sum_r r^{1/p'}\sum_{b\ge r}
 \Big(\frac{L_b}M\sum_{j\in I_b}P_j\Big)^{1/p}\\
 &=\sum_b\Big(\frac{L_b}M\sum_{j\in I_b}P_j\Big)^{1/p}
           \sum_{r\le b}r^{1/p'}\\
 &\lesssim_p\sum_b b^{1/p'}\Big(\frac{L_b}M\sum_{j\in I_b}P_j\Big)^{1/p}.
\end{align*}
By H\"older's inequality the last sum is at most
\[
 P^{1/p}\Big(\sum_b b(L_b/M)^{1/(p-1)}\Big)^{1/p'}.
\]
For $b\ge4$ with $I_b\ne\varnothing$, $I_{b/2}$ contains $b/4$ indices and $\ell_j\ge L_b$ there. Thus
$$
 b(L_b/M)^{1/(p-1)}\le4\sum_{j\in I_{b/2}}(\ell_j/M)^{1/(p-1)}.
$$
The groups with $b=1,2$ contribute at most $3c$. Summing over $b$ and applying \eqref{budget}, we conclude that $\sum_b b(L_b/M)^{1/(p-1)}\le7c$. In particular, $\norm{E_g}_{L_p}\lesssim_p P^{1/p}$.
\end{proof}

\begin{lemma}\label{lem:small}
For a dyadic integer $R\ge1$ and $g$ with $U(g)\le1$, define $S_R(g):[M]\to\mathbb K$ by
\[
 S_R(g)(s)=\sum_{j>R}\sigma_{sj}g_j(\pi_j(s))
                  \one_{\{|g_j(\pi_j(s))|\le R^{-\gamma}\}}.
\]
There is a constant $C_p$ such that, with probability at least $7/8$, simultaneously for all such $R$ and $g$,
\[
 \#\{s\in[M]:|S_R(g)(s)|>C_pR^{1-\gamma}\}
 <\lceil MR^{1-p}\rceil .
\]
\end{lemma}
\begin{proof}
Fix $R$. For $j>R$, set the values of $g_j$ of modulus greater than $R^{-\gamma}$ to zero and round the real and imaginary parts of the remaining values towards zero to multiples of $R^{-\gamma}(R/j)^2$. The resulting functions $v_j$ on $[\ell_j]$ satisfy $\sum_{j>R}\norm{v_j}_{L_2}^2\le1$. Consequently, for every $s\in[M]$,
\[
 \left|S_R(g)(s)-\sum_{j>R}\sigma_{sj}v_j(\pi_j(s))\right|
 \le\sqrt2 R^{-\gamma}\sum_{j>R}(R/j)^2
 \le\sqrt2 R^{1-\gamma}.
\]
Each value $v_j(i)$ has at most $(1+2(j/R)^2)^2$ possibilities, including zero. Denote the number of possible families $(v_j)_{j>R}$ by $\mathcal N_R$. Since the lengths are decreasing, \eqref{budget} implies
\[
 j(\ell_j/M)^{1/(p-1)}\le1,
 \qquad \ell_j\le Mj^{1-p}.
\]
It follows that
\[
 \log\mathcal N_R\lesssim\sum_{j>R}\ell_j\log(ej/R)
 \le M\sum_{j>R}j^{1-p}\log(ej/R).
\]
For each integer $a\ge0$,
\begin{align*}
 \sum_{2^aR<j\le2^{a+1}R}j^{1-p}\log(ej/R)
 &\le (2^aR)^{2-p}\big(1+(a+1)\log2\big)\\
 &\lesssim (a+1)R^{2-p}2^{-a(p-2)}.
\end{align*}
Since $p>2$, summing over $a$ gives $\log\mathcal N_R\lesssim_p MR^{2-p}$.

Fix a family $(v_j)_{j>R}$, a set $I\subseteq[M]$ of $h$ rows and scalars $(\theta_s)_{s\in I}\in\Theta^I$. Put
\[
 Z_s=\sum_{j>R}\sigma_{sj}v_j(\pi_j(s))\qquad(s\in I).
\]
Conditionally on the maps $\pi_j$, the random scalars $\sigma_{sj}$ are independent and uniform on $\Theta$. For $|z|\le1$, symmetry of a uniform scalar $\sigma$ gives
\[
 \E_\sigma e^{\operatorname{Re}(\sigma z)}
 =\E_\sigma\cosh(\operatorname{Re}(\sigma z))
 \le 1+(\cosh 1-1)|z|^2\le1+|z|^2,
\]
by the power series for $\cosh$. Let $\E_\sigma$ denote expectation over the scalars with the maps $\pi_j$ fixed. Since $R^\gamma|v_j(i)|\le1$, independence gives
\begin{align*}
 &\E_\sigma\exp\Big(R^\gamma\sum_{s\in I}\operatorname{Re}(\theta_s Z_s)\Big)\\
 &\quad=\prod_{j>R}\prod_{s\in I}\E_\sigma
 \exp\Big(R^\gamma\operatorname{Re}\big(\theta_s\sigma_{sj}v_j(\pi_j(s))\big)\Big)\\
 &\quad\le\prod_{j>R}\prod_{s\in I}\big(1+R^{2\gamma}|v_j(\pi_j(s))|^2\big).
\end{align*}
Taking expectations over the independent maps and applying \eqref{mac} to $f_j(i)=1+R^{2\gamma}|v_j(i)|^2$ gives
\begin{equation}\label{eq:phase}
 \E\exp\Big(R^\gamma\sum_{s\in I}\operatorname{Re}(\theta_s Z_s)\Big)
 \le\prod_{j>R}(1+R^{2\gamma}\norm{v_j}_{L_2}^2)^h
 \le e^{hR^{2\gamma}}.
\end{equation}
Take $h=\lceil MR^{1-p}\rceil$. If $|Z_s|>2A R^{1-\gamma}$ for every $s\in I$, one can choose $\theta_s\in\Theta$ so that
\[
 \operatorname{Re}(\theta_s Z_s)>A R^{1-\gamma}\qquad(s\in I).
\]
For each fixed choice of $I$, $(v_j)_{j>R}$ and $(\theta_s)_{s\in I}$, Markov's inequality and \eqref{eq:phase} give
\[
 \Prob\left\{R^\gamma\sum_{s\in I}\operatorname{Re}(\theta_s Z_s)>AhR\right\}
 \le \exp(-AhR+hR^{2\gamma}).
\]
Summing over all choices gives
$$
 \exp(C_pMR^{2-p})\binom Mh 4^h\exp(-AhR+hR^{2\gamma}).
$$
Since $MR^{2-p}\le hR$ and $M/h\le R^{p-1}$, the logarithm of this probability bound is at most
$$
 h\big(C_pR+1+(p-1)\log R+\log4-AR+R^{2\gamma}\big).
$$
Because $2\gamma<1$, it is at most $-ARh/2$ for all $R\ge1$ if $A=A_p$ is sufficiently large. The sum over dyadic $R\ge1$ is then less than $1/8$. The claimed estimate follows from the bound on the rounding error.
\end{proof}

\begin{lemma}\label{lem:tail}
There is a constant $C_p>0$ such that, with probability at least $3/4$, simultaneously for every $g$ with $U(g)\le1$ and every dyadic integer $R\ge1$,
\[
 \frac1M\sum_{\substack{s\in[M]\\ |Tg(s)|>C_p R^{1-\gamma}}}|Tg(s)|^p
 \le C_p(P(g)+R^{1-p\gamma}).
\]
\end{lemma}
\begin{proof}
Work on the intersection of the events of Lemmas~\ref{lem:ranks} and \ref{lem:small}, which has probability at least $3/4$. Fix $g$ with $U(g)\le1$ and a dyadic integer $R$. In each row,
\[
 \sum_{\substack{1\le j\le J\\ |g_j(\pi_j(s))|>R^{-\gamma}}}
 |g_j(\pi_j(s))|
 \le E_g(s)+\sum_{r<R\ \mathrm{dyadic}}r^{1-\gamma}
 \le E_g(s)+C_p R^{1-\gamma}.
\]
Indeed, in the notation of Lemma~\ref{lem:ranks}, ranks $[r,2r)$ contribute at most $rY_r(s)$ if $z_r(s)\ge r^{-\gamma}$. Otherwise their contribution vanishes for $r\ge R$ and is at most $r^{1-\gamma}$ for $r<R$.

The sum of the terms with $j\le R$ and modulus at most $R^{-\gamma}$ has modulus at most $R^{1-\gamma}$. Thus
\[
 |Tg(s)|\le E_g(s)+C_pR^{1-\gamma}+|S_R(g)(s)|.
\]
Put $W_0(s)=\max\{|Tg(s)|-E_g(s),0\}$. By Lemma~\ref{lem:small}, after enlarging $C_p$,
\[
 \frac1M\#\{s:W_0(s)>C_pR^{1-\gamma}\}\le R^{1-p}.
\]
For $H=2C_p R^{1-\gamma}$ we obtain
\begin{equation}\label{tail}
 \frac1M\sum_{|Tg(s)|>H}|Tg(s)|^p
 \lesssim_p P+\sum_{b\ge R\ {\rm dyadic}} b^{1-p\gamma}
 \lesssim_p P+R^{1-p\gamma}.
\end{equation}
On rows where $E_g\ge |Tg|/2$ we use $|Tg|^p\le2^pE_g^p$ and Lemma~\ref{lem:ranks}. On the other rows with $|Tg|>H$, choose the dyadic $b\ge R$ for which
$C_pb^{1-\gamma}<W_0\le C_p(2b)^{1-\gamma}$. For each $b$ these rows contribute at most
\[
 (2C_p)^p(2b)^{p(1-\gamma)} b^{1-p}\lesssim_p b^{1-p\gamma}
\]
to the average in \eqref{tail}. Since $\gamma>1/p$, the dyadic sum is bounded by $R^{1-p\gamma}/(1-2^{1-p\gamma})$. Taking $R=1$ in \eqref{tail} and adding the contribution from $|Tg(s)|\le 2C_p$ gives $\norm{Tg}_{L_p}^p\lesssim_p1$ for $U(g)\le1$. By homogeneity, $\norm{Tg}_{L_p}\lesssim_p U(g)$ on this event.
\end{proof}

\section{Approximation of \texorpdfstring{$L_p$}{Lp} norms}

Let $G$ be a standard real or circular complex Gaussian, respectively, normalized by $\E|G|^2=1$, and put $\beta=\E|G|^p$. For each $s\in[M]$, the random variables $Tg(s)$ and $\sqrt{V(g)}\,G$ have mean zero and satisfy $\E|Tg(s)|^2=\E|\sqrt{V(g)}\,G|^2=V(g)$.

\begin{lemma}\label{gauss}
Fix $H>0$ and put $f_H(z)=\min\{|z|^p,H^p\}$ for $z\in\mathbb K$. For every $\varepsilon>0$ there exists $\tau=\tau(p,H,\varepsilon)>0$ such that
\[
 \big|\E f_H(Tg(1))-\E f_H(\sqrt{V(g)}\,G)\big|\le\varepsilon
\]
whenever $V(g)\le1$ and $P(g)\le\tau$. The same $\tau$ works for all $J,M$ and all choices of the divisors $\ell_1,\ldots,\ell_J$.
\end{lemma}
\begin{proof}
For fixed $g$, $Tg(1)$ is a sum of independent centered random variables $\xi_j=\sigma_{1j}g_j(\pi_j(1))$. Since $\pi_j(1)$ is uniform on $[\ell_j]$ and $|\sigma_{1j}|=1$, we have $\sum_j\E|\xi_j|^2=V$ and $\sum_j\E|\xi_j|^p=P$. 

Suppose the conclusion fails for some $H$ and $\varepsilon$. Choose a sequence of families $g$ for which $P\to0$, $V\le1$ and the difference of the two expectations has absolute value greater than $\varepsilon$. The integers $J,M$ and the lengths $\ell_j$ may vary along the sequence. Passing to a subsequence, assume $V\to v\in[0,1]$.

For each $a>0$ the Lindeberg sum satisfies
$$
 \sum_j\E\big(|\xi_j|^2\one_{\{|\xi_j|>a\}}\big)\le a^{2-p}\sum_j\E|\xi_j|^p=a^{2-p}P.
$$
In the complex case multiplication by $i$ preserves the distribution of $\xi_j$. Its real and imaginary parts therefore have equal variance and zero covariance, so the covariance matrix of $(\operatorname{Re}Tg(1),\operatorname{Im}Tg(1))$ is $(V/2)I_2$. For $v>0$, the Lindeberg--Feller central limit theorem (see \cite[Chapter~3]{Durrett}) gives $Tg(1)\to\sqrt v\,G$ in distribution, by the Cramér--Wold device in the complex case. For $v=0$, $\E|Tg(1)|^2=V\to0$. Since $f_H$ is bounded and continuous,
\[
 \E f_H(Tg(1))\longrightarrow\E f_H(\sqrt v\,G)
 \quad\text{and}\quad
 \E f_H(\sqrt V\,G)\longrightarrow\E f_H(\sqrt v\,G),
\]
a contradiction.
\end{proof}

\begin{lemma}\label{sample}
For every $0<\delta<1$ there is $c=c(p,\delta)>0$ with the following property. If the positive divisors $\ell_1\ge\cdots\ge \ell_J$ of $M$ satisfy
\[
 \sum_{j=1}^J\left(\frac{\ell_j}{M}\right)^{1/(p-1)}\le c,
\]
then there are maps $\pi_j:[M]\to[\ell_j]$ whose fibers all have cardinality $M/\ell_j$ and scalars $\sigma_{sj}\in\Theta$ such that the operator
\[
 T:\prod_{j=1}^J L_p([\ell_j];\mathbb K)\longrightarrow L_p([M];\mathbb K),
 \qquad Tg(s)=\sum_{j=1}^J\sigma_{sj}g_j(\pi_j(s))
\]
satisfies
\begin{equation}\label{estimate}
 \big|\norm{Tg}_{L_p([M])}^p-\beta V(g)^{p/2}\big|\le\delta
 \quad\text{if } V(g)\le1,\quad P(g)\le c .
\end{equation}
\end{lemma}

\begin{proof}

Choose a sufficiently large dyadic integer $R$ and then $0<c\le1$ sufficiently small that
\[
 C_p(c+R^{1-p\gamma})\le\delta/4.
\]
Put $H=C_p R^{1-\gamma}$ and $f=f_H$ as in Lemma~\ref{gauss}. On the event of Lemma~\ref{lem:tail}, whenever $V\le1$ and $P\le c$,
\[
 0\le\norm{Tg}_{L_p}^p-\frac1M\sum_{s=1}^M f(Tg(s))
 \le\frac1M\sum_{|Tg(s)|>H}|Tg(s)|^p\le\delta/4.
\]
For $V\le1$, the error in replacing $|\sqrt V G|^p$ by $f(\sqrt V G)$ in expectation is at most $\E(|G|^p\one_{\{|G|>H\}})$. Increase $R$, if necessary, to make this error at most $\delta/4$. 

The rows are identically distributed but need not be independent. For fixed $g$ put
\[
 Z(g)=\frac1M\sum_{s=1}^M f(Tg(s)),\qquad \E Z(g)=\E f(Tg(1)).
\]
Let $L_H=pH^{p-1}$ be a Lipschitz constant for $f$. We use a concentration argument for independent random permutations (cf. McDiarmid \cite{McDperm}). Realize each $\pi_j$ by uniformly permuting a list containing $M/\ell_j$ labelled copies of each $i\in[\ell_j]$. Assign each copy an independent uniform scalar in $\Theta$ before permuting. This has the same distribution as the maps and scalars above. In each list reveal the labelled copies in decreasing order of $|g_j(i)|$, breaking ties in a fixed order. At each step reveal the position and scalar of one copy. Let $\mathcal F_b$ be the information after $b$ steps, with $\mathcal F_0$ trivial, and put $Z_b=\E[Z(g)\mid\mathcal F_b]$.

Given $\mathcal F_{b-1}$, consider two possible outcomes for a copy of modulus $a$. Interchanging the two proposed positions in its list and changing the scalar of this copy to the second proposed scalar gives a measure-preserving bijection between the two sets of completions. All other scalars stay with their copies. If the positions differ, the displaced copy has modulus at most $a$. Thus at most two values of $Tg$ change, each by at most $2a$. The two conditional means differ by at most $4aL_H/M$. Since $Z_{b-1}$ is an average of these means, $|Z_b-Z_{b-1}|\le4aL_H/M$.

Let $a_b$ be the modulus of the $b$th exposed copy, $1\le b\le MJ$. Each index in $[\ell_j]$ occurs $M/\ell_j$ times. Hence the increments are bounded by $d_b=4a_b L_H/M$, and
$$
 \sum_{b=1}^{MJ}d_b^2
 =\frac{16L_H^2}{M^2}\sum_j\frac{M}{\ell_j}\sum_{i=1}^{\ell_j}|g_j(i)|^2
 =\frac{16L_H^2 V}{M}.
$$
When $V=0$ the average is identically zero. Otherwise Azuma's inequality \cite{Azuma} gives
\begin{equation}\label{eq:azuma}
 \Prob\left\{\left|Z(g)-\E f(Tg(1))\right|>t\right\}
 \le 2\exp(-c_H Mt^2)
 \qquad(U(g)\le1).
\end{equation}
If the event in Lemma~\ref{lem:tail} holds, then for $g,h$ in the $U$-unit ball,
\begin{align*}
 |Z(g)-Z(h)|
 &\le L_H\norm{T(g-h)}_{L_1}\le C_p L_H U(g-h),\\
 |\E f(Tg(1))-\E f(Th(1))|
 &\le L_H(\E|T(g-h)(1)|^2)^{1/2}\le L_H U(g-h).
\end{align*}
The $U$-unit ball admits a $\rho$-net in the norm $U$ of at most $(1+2/\rho)^{2\sum \ell_j}$ elements. Choose $\rho>0$ so that $(C_p+1)L_H\rho\le\delta/8$. On the event of Lemma~\ref{lem:tail}, if $h$ is a net point with $U(g-h)\le\rho$, then
\[
 |Z(g)-\E Z(g)|\le |Z(h)-\E Z(h)|+(C_p+1)L_H\rho.
\]
Thus a bound of $\delta/8$ on the net gives $\delta/4$ on the ball. Apply \eqref{eq:azuma} at each point of the net with $t=\delta/8$. Since $\sum \ell_j\le c M$, the union bound is at most
$$
 2\exp\big(2cM\log(1+2/\rho)-c_H M(\delta/8)^2\big).
$$
Choose $c$ so that the coefficient of $M$ is at most $-c_H(\delta/8)^2/2$. Also $1\le\sum \ell_j\le cM$, so $M\ge1/c$. Decreasing $c$ again makes this probability less than $1/4$. By Lemma~\ref{gauss}, taking $c\le\tau(p,H,\delta/4)$ ensures that the Gaussian approximation error is at most $\delta/4$. With positive probability both the estimate on the net and the conclusion of Lemma~\ref{lem:tail} hold. For such a choice of permutations and scalars, whenever $V\le1$ and $P\le c$,
\begin{align*}
 \big|\norm{Tg}_{L_p}^p-\beta V^q\big|
 &\le \norm{Tg}_{L_p}^p-Z(g)+|Z(g)-\E Z(g)|\\
 &\quad+|\E Z(g)-\E f(\sqrt V G)|\\
 &\quad+\beta V^q-\E f(\sqrt V G)\le\delta .
\end{align*}
\end{proof}

\section{Proof of Theorem~\ref{thm:weights}: upper bound}

\subsection{Embeddings with bounded distortion}\label{sec:near}

We first embed $Y$ with distortion $1+\eps$ in dimension $O_{p,\eps}(F_1)$. Fix a minimizing $k$ in the definition of $F_1$. We construct $J$ functions $g_j(x):[\ell_j]\to\mathbb K$ depending linearly on $x\in\mathbb K^n$, with
\begin{equation}\label{lists}
 V(g(x))=\norm{Wx}_2^2,\quad P(g(x))\lesssim_p\norm{x}_X^p,\quad
 \sum_j \ell_j^{1/(p-1)}\lesssim_p F_1^{1/(p-1)}.
\end{equation}
The first identity gives $\beta V(g(x))^{p/2}=\beta\norm{Wx}_2^p$. The other two estimates allow us to apply Lemma~\ref{sample} with $M\lesssim_{p,\eps}F_1$ after repeating and rescaling the functions. We take each $\ell_j$ to be a power of two.

For $k>0$, choose a power of two $\ell\asymp_p k^q$ with sufficiently large comparison constant. The quantitative Dvoretzky theorem of Figiel, Lindenstrauss and Milman \cite[Theorem~2.6, its proof, and Example~3.1(ii)]{FLM}, applied to $\ell_p^\ell$ with its usual Euclidean structure, provides a Euclidean isometry $Q:\R^k\to\R^\ell$ for which
$$
 \norm{Qu}_p\lesssim_p \ell^{-\alpha}\norm{u}_2\qquad(u\in\R^k).
$$
With $\mu$ normalized surface measure, the median of $\norm{\theta}_p$ is at most $C_p \ell^{-\alpha}$ by the usual integral estimate on the Euclidean sphere
$$
 \int_{S^{\ell-1}}\norm{\theta}_p^p\,d\mu(\theta)
 =\ell\int_{S^{\ell-1}}|\theta_1|^p\,d\mu(\theta)\lesssim_p \ell^{1-p/2}.
$$
The dimensional condition is $k\le c_p \ell^{2/p}$. In the complex case extend $Q$ by complex linearity. For $u=x+iy$ with $x,y\in\R^k$ we have
\begin{align*}
 \norm{Qu}_2^2&=\norm{Qx}_2^2+\norm{Qy}_2^2=\norm{u}_2^2,\\
 \norm{Qu}_p&\le C_p \ell^{-\alpha}(\norm{x}_2+\norm{y}_2)
 \le \sqrt2 C_p \ell^{-\alpha}\norm{u}_2.
\end{align*}
Thus, with normalized counting measure, the linear map $J_\ell:\mathbb K^k\to L_p([\ell];\mathbb K)$, $J_{\ell}u=\sqrt \ell\,Qu$, satisfies
\begin{equation}\label{eq:Jl}
 \norm{J_{\ell}u}_{L_2}=\norm{u}_2,\qquad \norm{J_{\ell}u}_{L_p}=\ell^{1/2-1/p}\norm{Qu}_p\lesssim_p\norm{u}_2.
\end{equation}
Take $J_\ell(w_ix_i)_{i=1}^k$ as the first function. When $k=0$ there is no such function.

For each $i>k$ choose the largest dyadic integer $\ell\le n$ such that $\ell^\alpha w_i\le1$. For each $\ell$, partition the indices assigned to $\ell$ into sets of cardinality $\ell$, except possibly for one smaller set. To each such set $I=\{i_1,\ldots,i_d\}$ associate a function $g_j(x)$ on $[\ell]$ by
\[
 g_j(x)(a)=
 \begin{cases}
 \sqrt \ell\,w_{i_a}x_{i_a},&1\le a\le d,\\
 0,&d<a\le \ell.
 \end{cases}
\]
With $\ell_j=\ell$, its contributions to $V$ and $P$ are
\begin{align*}
 \norm{g_j(x)}_{L_2}^2&=\sum_{i\in I}w_i^2|x_i|^2,\\
 \norm{g_j(x)}_{L_p}^p&=\sum_{i\in I}(\ell^\alpha w_i)^p|x_i|^p
 \le\sum_{i\in I}|x_i|^p.
\end{align*}
Call a set $I$ complete if $|I|=\ell$.

If $I$ is complete and $2\ell\le n$, maximality gives $(2\ell)^\alpha w_i>1$ for each $i\in I$. Dividing its contribution $\ell^{1/(p-1)}$ to the sum in \eqref{lists} equally among its $\ell$ coordinates, we obtain
$$
 \ell^{1/(p-1)-1}=\ell^{-2\alpha p'}\lesssim_p w_i^{2p'}.
$$
For each $\ell$ there is at most one set with cardinality less than $\ell$, and there is at most one complete set with $2\ell>n$. Together their contribution is bounded by
$$
 2\sum_{a=0}^{\lfloor\log_2 n\rfloor}2^{a/(p-1)}\lesssim_p n^{1/(p-1)}.
$$
When $k>0$, the function corresponding to the first $k$ coordinates contributes $O_p(k^{q/(p-1)})$ to the sum in \eqref{lists} and $O_p(\norm{Wx}_2^p)$ to $P$. The complete sets with $2\ell\le n$ formed from indices $i>k$ contribute at most $C_p\sum_{i>k}w_i^{2p'}$ to the sum in \eqref{lists}. Summing these estimates gives
$$
 \sum_j \ell_j^{1/(p-1)}\lesssim_p k^{q/(p-1)}+n^{1/(p-1)}+\sum_{i>k}w_i^{2p'}\lesssim_p F_1^{1/(p-1)}.
$$
Indeed, $F_1=n+k^q+(\sum_{i>k}w_i^{2p^\prime})^{p-1}$ for the minimizing $k$, so each of the three terms is at most $F_1^{1/(p-1)}$. The identity for $V$ and the estimate for $P$ in \eqref{lists} follow by summing the contributions of the functions.

Fix $0<\delta<1$ and let $c=c(p,\delta)$ be as in Lemma~\ref{sample}. Replace each function $g_j(x)$ by $L$ copies of $L^{-1/2}g_j(x)$. Denote the resulting family by $h(x)$ and its lengths, in decreasing order, by $m_1,\ldots,m_{LJ}$. Then
\begin{align*}
 V(h(x))&=V(g(x))=\norm{Wx}_2^2,\\
 P(h(x))&=L^{1-p/2}P(g(x))\lesssim_p L^{1-p/2}\norm{x}_X^p.
\end{align*}
Since $p>2$, we can fix $L=L(p,\delta)$ so that $P(h(x))\le c$ whenever $\norm{x}_X\le1$. Put
\[
 S_0=\sum_{i=1}^{LJ}m_i^{1/(p-1)}
 =L\sum_{j=1}^J\ell_j^{1/(p-1)}
 \lesssim_{p,\delta}F_1^{1/(p-1)}.
\]
Let $M$ be the smallest power of two at least $\max\{F_1,(S_0/c)^{p-1}\}$. Then $M\lesssim_{p,\delta}F_1$, and each $m_i$ divides $M$ since it is a power of two at most $S_0^{p-1}\le M$. Moreover,
\[
 \sum_{i=1}^{LJ}(m_i/M)^{1/(p-1)}=M^{-1/(p-1)}S_0\le c.
\]
Choose $T$ as in Lemma~\ref{sample} for these lengths and define
\[
 S:X\longrightarrow\ell_p^M(\mathbb K),\qquad
 Sx=(\beta M)^{-1/p}T(h(x)).
\]
For $\norm{x}_X\le1$, we have $V(h(x))\le1$, so \eqref{estimate} gives
\[
 \big|\norm{Sx}_p^p-\norm{Wx}_2^p\big|
 =\frac1\beta\left|\norm{T(h(x))}_{L_p([M])}^p-\beta V(h(x))^{p/2}\right|
 \le\frac\delta\beta.
\]
By homogeneity the bound for arbitrary $x$ is $(\delta/\beta)\norm{x}_X^p$.

Let $A:Y\to\ell_p^{n+M}(\mathbb K)$ be given by $Ax=(x,Sx)$ and set $\lambda=\delta/\beta<1$. Since $\norm{x}_X^p\le\norm{x}_Y^p$,
$$
 (1-\lambda)\norm{x}_Y^p\le \norm{Ax}_p^p\le(1+\lambda)\norm{x}_Y^p.
$$
The distortion on $Y$ is at most $((1+\lambda)/(1-\lambda))^{1/p}$, and on $X$ it is at most $(2(1+\lambda)/(1-\lambda))^{1/p}$. Choose $\delta$ so that these are at most $1+\eps$ and $2^{1/p}+\eps$, respectively. The target dimension is $n+M\lesssim_{p,\eps}F_1$.

\subsection{Dependence on the distortion}

Take $t\ge1$ and a minimizing $k$ for $F_t$. For $k<n$, put $x''=(x_i)_{i>k}$ and
\[
 b=\Big(\sum_{i>k}w_i^2|x_i|^2\Big)^{1/2}.
\]
Apply the construction of Section~\ref{sec:near} to the last $n-k$ coordinates with weights $w_i/t$, choosing $\eps=2-2^{1/p}$. After rescaling, the resulting map $B:\mathbb K^{n-k}\to\ell_p^{N_0}(\mathbb K)$ satisfies
\[
 \max\{\norm{x''}_p,b/t\}\le\norm{Bx''}_p\le2\max\{\norm{x''}_p,b/t\}.
\]
Denote the minimization index for these rescaled weights by $j$, $0\le j\le n-k$. Taking $j=0$ gives the term
\[
 \Big(\sum_{i>k}(w_i/t)^{2p'}\Big)^{p-1}
 =t^{-2p}\Big(\sum_{i>k}w_i^{2p'}\Big)^{p-1}.
\]
Thus
$$
 N_0\le C_p\left[n+t^{-2p}\Big(\sum_{i>k}w_i^{2p'}\Big)^{p-1}\right].
$$
For $k>0$, partition $[k]$ into $s=\min\{k,\lfloor t^{1/\alpha}\rfloor\}$ sets $I_1,\ldots,I_s$ whose cardinalities differ by at most one. Applying \eqref{eq:Jl} in dimension $|I_j|$ gives maps
\[
 R_j:\mathbb K^{|I_j|}\longrightarrow L_p([\ell_j];\mathbb K),
 \qquad \ell_j\asymp_p |I_j|^q.
\]
Put $u_j=(w_ix_i)_{i\in I_j}$ and $a_j=\norm{u_j}_2$. With normalized counting measure on $[\ell_j]$,
\[
 a_j=\norm{R_ju_j}_{L_2}\le\norm{R_ju_j}_{L_p}
 =\norm{\ell_j^{-1/p}R_ju_j}_{\ell_p^{\ell_j}}\lesssim_p a_j.
\]
Thus the sum of the $p$th powers of the norms of the group images is at least $\sum_{j=1}^s a_j^p$. By H\"older,
$$
 \Big(\sum_{j=1}^s a_j^p\Big)^{1/p}\ge s^{-\alpha}
 \Big(\sum_{j=1}^s a_j^2\Big)^{1/2}
 =s^{-\alpha}\norm{(w_ix_i)_{i\le k}}_2.
$$
By the choice of $s$, $s^{-\alpha}\ge t^{-1}$. The group sizes are at most $\lceil k/s\rceil\le 2k/s$. The total number of coordinates is therefore at most $C_p s(2k/s)^q$. If $s=k$, this is $O_p(k)$. Otherwise $s=\lfloor t^{1/\alpha}\rfloor\ge t^{1/\alpha}/2$, and $s^{1-q}\lesssim_p t^{(1-q)/\alpha}=t^{-p}$. Hence the groups require $O_p(k+k^qt^{-p})$ coordinates.

Put $N_0=b=0$ if $k=n$ and $s=0$ if $k=0$. Define
\[
 A_t:X\longrightarrow\ell_p^N(\mathbb K),
 \qquad N=n+N_0+\sum_{j=1}^s\ell_j,
\]
by
\[
 A_tx=\big(x,Bx'',(\ell_j^{-1/p}R_ju_j)_{j=1}^s\big).
\]
The term $Bx''$ is omitted when $k=n$, and the last block is absent when $k=0$. Put
\[
 a=\Big(\sum_{i\le k}w_i^2|x_i|^2\Big)^{1/2}.
\]
Since $\norm{Wx}_2^2=a^2+b^2$, we have
$$
 \norm{A_tx}_p\ge\max\{\norm{x}_p,a/t,b/t\}
 \ge \norm{x}_X/(\sqrt2 t).
$$
The image of the last $n-k$ coordinates has norm at most $2\max\{\norm{x}_p,b/t\}\le2\norm{x}_X$. Also, by \eqref{eq:Jl}, the $\ell_p$ norm of the group images is at most
$C_p(\sum_j a_j^p)^{1/p}\le C_p(\sum_j a_j^2)^{1/2}=C_pa$. Therefore $\norm{A_tx}_p\lesssim_p\norm{x}_X$. Since $\norm{x}_X\le\norm{x}_Y\le2^{1/p}\norm{x}_X$, there is a constant $K_p\ge2$ depending only on $p$ such that the distortion on either space is at most $K_pt$. Adding the dimensions of the three parts gives
\[
 N\lesssim_p n+t^{-2p}\Big(\sum_{i>k} w_i^{2p'}\Big)^{p-1}+k+k^qt^{-p}
 \le 2F_t,
\]
since $k\le n$ and $k$ minimizes the expression in the definition of $F_t$. For $D\ge K_p$ choose $t=D/K_p$ and use $F_t\le K_p^{2p}F_D$. For the remaining admissible values of $D$, use $F_1\le D^{2p}F_D\le K_p^{2p}F_D$ and the first construction with sufficiently small error.

\subsection{Equal weights}

When all weights are equal, one of the two choices $k=0$ and $k=n$ gives the minimum in the definition of $F_D$ up to a factor depending only on $p$.

\begin{lemma}\label{lem:sym}
If $w_i=w$ for all $i$, then, for $D\ge1$,
\begin{equation}\label{sym}
 F_D\asymp_p n+\min\{D^{-p}n^{p/2},D^{-2p}w^{2p}n^{p-1}\}.
\end{equation}
\end{lemma}
\begin{proof}
The choices $k=n$ and $k=0$ give the upper bound, since $(nw^{2p'})^{p-1}=n^{p-1}w^{2p}$. If $k\ge n/2$, then $k^q/D^p\ge 2^{-q}n^q/D^p$. If $k<n/2$, then
$$
 D^{-2p}((n-k)w^{2p'})^{p-1}\ge 2^{1-p} D^{-2p}n^{p-1}w^{2p}.
$$
Taking the minimum over $k$ proves the reverse inequality.
\end{proof}

For fixed $D>2^{1/p}$, the estimate for $X$ and \eqref{sym} give
\begin{align*}
 m(X_{p,w}^n,D)
 &\asymp_{p,D} n+\min\{n^{p/2},w^{2p}n^{p-1}\}\\
 &\asymp \min\{n^{p/2},n+w^{2p}n^{p-1}\},
\end{align*}
since $n\le n^{p/2}$. The same comparison gives the lower bound in \eqref{eq:main} for every $D\ge1$.

\section{Consequences of Theorem~\ref{thm:weights}}

For each $i$, replace the weights $w_1,\ldots,w_i$ on the first $i$ coordinates by their minimum $w_i$. The resulting dimensions need not determine the order of $m(X,2)$.

\begin{corollary}\label{cor:log}
For $w_i^2=\min\{1,n^{1/p}i^{-1/p'}\}$ we have
\[
 \max_{1\le i\le n} m_p^{\mathbb K}(i,w_i;2)\lesssim_p n,
 \qquad m(X,2)\asymp_p n(\log(en))^{p-1}.
\]
\end{corollary}
\begin{proof}
Since $w_i^{2p}i^{p-1}\le n$, the first assertion follows from Theorem~\ref{thm:weights} and \eqref{sym}. For the upper bound on $m(X,2)$ take $k=0$ in the definition of $F_2$ and use
$$
 \sum_{i=1}^n w_i^{2p'}\le n^{1/(p-1)}\sum_{i=1}^n i^{-1}
 \le n^{1/(p-1)}\log(en).
$$
For the lower bound set $a=\max\{1/2+1/p,1/(p-1)\}<1$. If $k\le n^a$, then for $i>\lceil n^a\rceil$ the weights satisfy $w_i^{2p'}=n^{1/(p-1)}i^{-1}$. For all sufficiently large $n$ (depending on $p$),
$$
 \sum_{i>k}w_i^{2p'}\ge n^{1/(p-1)}\log\frac{n+1}{\lceil n^a\rceil+1}\gtrsim_p n^{1/(p-1)}\log(en).
$$
Raising the tail sum to the power $p-1$ gives a lower bound of order $n(\log(en))^{p-1}$. If $k>n^a$, then $aq\ge p/4+1/2$ and
\[
 \frac{k^q}{n(\log(en))^{p-1}}\ge
 \frac{n^{(p-2)/4}}{(\log(en))^{p-1}}\longrightarrow\infty.
\]
For the finitely many smaller values of $n$, the bound $F_2\ge n$ suffices. Thus $F_2\asymp_p n(\log(en))^{p-1}$, and the conclusion follows from Theorem~\ref{thm:weights}.
\end{proof}

\begin{corollary}\label{cor:independent}
Let $f_1,\dots,f_n$ be independent centered random variables on a probability space, normalized in $L_p$ and ordered by decreasing $w_i=\norm{f_i}_{L_2}$. If $E$ is their linear span, then $m(E,D)\asymp_p F_D$ for $D\ge D_0(p)$, where $D_0(p)$ depends only on $p$.
\end{corollary}
\begin{proof}
Rosenthal's inequality \cite{Ros} gives an isomorphism $X\to E$, $(x_i)\mapsto\sum_i x_if_i$, of distortion at most $L=L(p)\ge1$. Thus $m(X,LD)\le m(E,D)\le m(X,D/L)$ for $D\ge L$. By the definition of $F_D$, $F_{LD}\ge L^{-2p}F_D$ and $F_{D/L}\le L^{2p}F_D$. Theorem~\ref{thm:weights} now gives the two estimates for $D\ge D_0(p)=L(2^{1/p}+1)$.
\end{proof}

\section{Proof of Theorem~\ref{thm:endpoint}}

\subsection{Existence at the critical distortion}

Let $b=\max\{1,\norm{W:\ell_p^n\to\ell_2^n}^p\}$. If $b=1$ the identity suffices. Otherwise
$$
 \norm{x}_X^p\le\norm{x}_p^p+(1-b^{-1})\norm{Wx}_2^p .
$$
Indeed, $\norm{x}_p^p\ge b^{-1}\norm{Wx}_2^p$, and the right-hand side also dominates $\norm{x}_p^p$. Choose a linear map $J:\ell_2^n(\mathbb K)\to\ell_p^M(\mathbb K)$ with
$$
 \norm{u}_2^p\le\norm{Ju}_p^p\le(1-b^{-1})^{-1}\norm{u}_2^p.
$$
The existence of $J$ is a special case of the almost isometric embedding theorem for finite-dimensional subspaces of $L_p$ \cite{PTdiscretization}: the Euclidean norm is represented isometrically in $L_p$ by normalized Gaussian linear combinations. The map
\[
 A:X\longrightarrow\ell_p^{n+M}(\mathbb K),\qquad
 Ax=\big(x,(1-b^{-1})^{1/p}JWx\big),
\]
satisfies
$$
 \norm{x}_X^p\le\norm{Ax}_p^p\le\norm{x}_p^p+\norm{Wx}_2^p\le2\norm{x}_X^p.
$$

\subsection{The lower bound on distortion and dimension}

For the lower bounds, pair a vector supported on at most $s$ coordinates with a constant vector on the complement of its support. For $n=tm_0$ and $w=m_0^{-\alpha}$, the two errors in the estimates for the sum and difference of these vectors will be bounded by constant multiples of
\[
 t^{1-q}\qquad\text{and}\qquad(s/m_0)^{2\alpha}.
\]
With $s=t^2$ these quantities have the same order when $m_0$ is of order $t^{q+2}$, since $2\alpha q=q-1$.

For a sufficiently large integer $t$ put
$$
 m_0=\lceil t^{q+2}\rceil,\qquad n=tm_0,\qquad
 w_i=w=m_0^{-\alpha},\qquad B=t^{q-1},\qquad s=t^2.
$$
Since $2\alpha p=p-2$ and $n=tm_0$,
$$
 w^{2p}n^{p-1}=m_0^{-(p-2)}(tm_0)^{p-1}=nt^{p-2}=nB^2\le n^q,
$$
where $B^2=t^{2(q-1)}\le (tm_0)^{q-1}=n^{q-1}$. For this choice of weights, $X=X_{p,w}^n(\mathbb K)$. By Theorem~\ref{thm:weights} and \eqref{sym}, $m(X,2)\asymp_p nB^2$. Let $T:X\to\ell_p^N(\mathbb K)$ be a linear embedding, scaled so that $\norm{x}_X\le\norm{Tx}_p\le D\norm{x}_X$ for all $x\in X$. If $x$ is an $\ell_p$-unit vector supported on $S\subseteq[n]$ with $|S|\le s$, put $y=\one_{[n]\setminus S}/(w\sqrt{n-|S|})$, identifying the indicator with its vector of values in $\mathbb K^n$. By H\"older, $w\norm{x}_2\le w s^\alpha=(s/m_0)^\alpha\le1$. Also $w\norm{y}_2=1$ and
$$
 \norm{y}_p^p=w^{-p}(n-|S|)^{1-q}=(m_0/(n-|S|))^{q-1}\le1,
$$
for sufficiently large $t$. Thus $\norm{x}_X=\norm{y}_X=1$. Since the supports are disjoint, $\norm{x\pm y}_p^p=1+\norm{y}_p^p$ and $w^2\norm{x\pm y}_2^2=1+w^2\norm{x}_2^2$. Hence
$$
 \norm{x\pm y}_X^p\le\max\left\{1+\left(\frac{m_0}{n-|S|}\right)^{q-1},
             \big(1+(s/m_0)^{2\alpha}\big)^q\right\}\le1+C_p/B.
$$
Indeed, $n-|S|\ge n/2$ and $s/m_0\le t^{-q}$, so the two small quantities are bounded by $(2/t)^{q-1}$ and $t^{-2\alpha q}=B^{-1}$. Apply $(1+h)^q\le1+q2^{q-1}h$ for $0\le h\le1$. Clarkson's inequality \cite{Clarkson} gives
$$
 2\le\norm{Tx}_p^p+\norm{Ty}_p^p\le\frac{\norm{T(x+y)}_p^p+\norm{T(x-y)}_p^p}{2}
 \le D^p(1+C_p/B).
$$
Letting $t\to\infty$ shows that $D\ge 2^{1/p}$ for any universal distortion $D$. If $D^p=2+\eta$ with $0\le\eta\le1$, put $H=\eta+B^{-1}$. Since $\norm{Ty}_p\ge1$, we obtain
\[
 \norm{Tx}_p^p\le(2+\eta)(1+C_p/B)-1
 \le1+\eta+3C_p/B.
\]
By homogeneity and $\norm{Tx}_p\ge\norm{x}_X$, this gives
\begin{equation}\label{sp}
 \norm{x}_p^p\le\norm{Tx}_p^p\le(1+C_pH)\norm{x}_p^p
 \quad\text{on every support of size at most }s .
\end{equation}

Fix a row $a=(a_i)_{i=1}^n$ of $T$ and permute the coordinates so that $|a_1|\ge\cdots\ge|a_n|$. For scalars $\lambda,\mu\in\mathbb K$, convexity gives
\begin{equation}\label{eq:scalar}
 \frac{|\lambda+\mu|^p+|\lambda-\mu|^p}2-|\lambda|^p-|\mu|^p
 \ge(2^q-2)\min\{|\lambda|^p,|\mu|^p\}.
\end{equation}
Indeed, the parallelogram identity and Jensen's inequality give
$$
 \frac{|\lambda+\mu|^p+|\lambda-\mu|^p}{2}\ge(|\lambda|^2+|\mu|^2)^q.
$$
Writing $A_0=\max\{|\lambda|^2,|\mu|^2\}$ and $B_0=\min\{|\lambda|^2,|\mu|^2\}$, the function $t\mapsto(t+B_0)^q-t^q-B_0^q$ is increasing on $[B_0,\infty)$, since its derivative is $q((t+B_0)^{q-1}-t^{q-1})\ge0$. Its value at $B_0$ is $(2^q-2)B_0^q$, so its value at $A_0$ is at least this large.

Write
\[
 a=(a_1,u,v),\qquad u=(a_2,\ldots,a_s),\qquad v=(a_{s+1},\ldots,a_n).
\]
Put
\[
 I=\{i\le s:i\text{ is odd}\},\qquad J=\{i\le s:i\text{ is even}\},
\]
where $i$ ranges over $1,\ldots,s$. Choose $\ell_p$-unit vectors on these sets attaining the dual norms of the respective row restrictions. Denote these vectors by $x,y$. Their supports are disjoint, so $\norm{x\pm y}_p^p=2$. By \eqref{sp},
$$
 \frac{\norm{T(x+y)}_p^p+\norm{T(x-y)}_p^p}{2}
 -\norm{Tx}_p^p-\norm{Ty}_p^p\le 2C_pH.
$$
Applying \eqref{eq:scalar} to each row and keeping only the nonnegative contribution of the chosen row gives $(2^q-2)\min\{\norm{a_I}_{p'}^p,\norm{a_J}_{p'}^p\}\le2C_pH$. Since $|a_{2j-1}|\ge|a_{2j}|$, the smaller norm is $\norm{a_J}_{p'}$. Furthermore, $|a_{2j+1}|\le |a_{2j}|$ whenever $2j+1\le s$ and $j\ge1$. It follows that $\sum_{i=2}^s|a_i|^{p'}\le2\sum_{i\in J}|a_i|^{p'}$, and therefore $\norm{(a_2,\ldots,a_s)}_{p'}^p\lesssim_p H$. H\"older's inequality gives $\norm{u}_2^2=\sum_i|u_i||u_i|\le\norm{u}_{p'}\norm{u}_p$, whence
$$
 \norm{u}_2^p\le\norm{u}_{p'}^{p/2}\norm{u}_p^{p/2}
 \lesssim_p H^{1/2}\norm{a}_p^{p/2}.
$$
Since $\norm{x}_X=\norm{x}_p$ on supports of cardinality at most $s$ and $\norm{Tx}_p\le D\norm{x}_X$, the first $s$ entries have $\ell_{p'}$ norm at most $D$. Thus $s\norm{v}_\infty^{p'}\le\sum_{i=1}^s|a_i|^{p'}\le D^{p'}$, so $\norm{v}_\infty\le Ds^{-1/p'}$. Apply the upper bound for $T$ to the vector whose first $s$ coordinates are zero and whose remaining coordinates are $\overline v$. Since $\norm{v}_p^p\le\norm{v}_\infty^{p-2}\norm{v}_2^2$,
$$
 \norm{v}_2^2\le D\max\{\norm{v}_\infty^{1-2/p}\norm{v}_2^{2/p},w\norm{v}_2\}.
$$
If $v\ne0$ and the second term is the maximum, then $\norm{v}_2\le Dw\le Ds^{-\alpha}$. Otherwise
$$
 \norm{v}_2^{2-2/p}\le D(Ds^{-1/p'})^{1-2/p},
$$
and raising both sides to the power $p^{\prime}/2=1/(2-2/p)$ gives $\norm{v}_2\le D s^{-(p-2)/(2p)}=Ds^{-\alpha}$. The same bound holds if $v=0$. Since $s=t^2$ and $D^p\le3$, $\norm{v}_2^p\lesssim_p t^{-(p-2)}=B^{-2}$. 

For each row $a$, write $u(a)$ and $v(a)$ for the two vectors defined above, ordering the coordinates separately in each row by decreasing modulus. Let $\epsilon=(\epsilon_i)_{i=1}^n$ be a vector of independent random signs, each taking the values $1$ and $-1$ with probability $1/2$. By Khintchine's inequality \cite{Kh}, summing over the rows $a$ of $T$ gives
\begin{equation}\label{eq:rowsum}
 nB=w^p n^q\le\E\norm{T\epsilon}_p^p\lesssim_p\sum_a\norm{a}_2^p
 \lesssim_p n+\sqrt{HnN}+N/B^2.
\end{equation}
To estimate the sum in \eqref{eq:rowsum}, use
\[
 \sum_a\norm{a}_p^p=\sum_{i=1}^n\norm{Te_i}_p^p\le D^p\sum_{i=1}^n\norm{e_i}_X^p=D^pn.
\] For each row $\norm{a}_2^p\le3^{q-1}(|a_1|^p+\norm{u(a)}_2^p+\norm{v(a)}_2^p)$. The sum of the $|a_1|^p$ terms is at most $D^pn$. By Cauchy--Schwarz, the sum of the $\norm{u(a)}_2^p$ terms is at most
$$
 \sum_a\norm{u(a)}_2^p\le C_p H^{1/2}\sum_a\norm{a}_p^{p/2}\le C_p\sqrt{HN}\Big(\sum_a\norm{a}_p^p\Big)^{1/2}\lesssim_p\sqrt{HnN},
$$
and $\sum_a\norm{v(a)}_2^p\le C_pN/B^2$. For large $t$ the term $C_p n$ is at most $nB/2$. Thus at least one of $\sqrt{HnN}$ and $N/B^2$ is bounded below by $c_p nB$. In the first case $HnN\ge c_p^2n^2B^2$, and in the second $N\ge c_p nB^3$. Since $H\ge B^{-1}$,
$$
 N\gtrsim_p\min\{nB^2/H,nB^3\}=nB^2/H.
$$
Since $n\asymp t^{q+3}$ and $(q-1)/(q+3)=(p-2)/(p+6)$, we have $B=t^{q-1}\asymp_p n^{(p-2)/(p+6)}$. Substituting $H=\eta+B^{-1}$ and $m(X,2)\asymp_p nB^2$ gives
\[
 m\big(X,(2+\eta)^{1/p}\big)
 \gtrsim_p\frac{nB^2}{\eta+B^{-1}}
 \asymp_p\frac{m(X,2)}{\eta+n^{-(p-2)/(p+6)}}.
\]
Taking $\eta=0$ gives the assertion at the critical distortion.

\section{Euclidean sections}

In this section all spaces are real. A $k$-dimensional subspace $F$ of $E$ is called a Euclidean section of $E$ of distortion at most two if there is a linear isomorphism $T:\ell_2^k\to F$ such that
\[
 \norm{u}_2\le\norm{Tu}_E\le 2\norm{u}_2\qquad(u\in\mathbb R^k).
\]
For a nonzero finite-dimensional normed space $E$, let $k(E)$ denote the largest dimension of such a subspace.

Recall that $X$ is $\mathbb R^n$ with the norm
\[
 \norm{x}_X=\max\left\{\norm{x}_p,\left(\sum_{i=1}^n w_i^2|x_i|^2\right)^{1/2}\right\},
 \qquad 1\ge w_1\ge\cdots\ge w_n\ge0.
\]
In the case of a common weight $w$, Johnson and Schechtman \cite[Proposition~1 and the preceding discussion]{JS} showed that $k(X_{p,w}^n)\asymp_p nw^2$ for $w\ge n^{1/p-1/2}$. When $w$ is smaller, the maximum norm is just the $\ell_p$ norm, whose Euclidean sections were estimated in \cite[Example~3.1(ii)]{FLM}.

For $w=n^{1/(2p)-1/4}$, Johnson and Schechtman \cite[remark following Proposition~2]{JS} observed that
\[
 k(X_{p,w}^n)\asymp_p n^{1/2+1/p}
 \qquad\text{whereas}\qquad
 m(X_{p,w}^n,2)\ge c_p n^{p/2}.
\]
For arbitrary weights we obtain sharp bounds for $m(X,2)$ in terms of $k(X)$ and $n$.

\begin{corollary}\label{geom}
For $r=k(X)$ one has $r\asymp_p n^{2/p}+\sum_i w_i^2$ and
$$
 r^{p/2}\lesssim_p m(X,2)
 \lesssim_p\min\{n^{p/2},r^{p^2/(p+2)}\}.
$$
Both bounds are attained up to constants for every prescribed order $n^{2/p}\le r_0\le n$ of $r$.
\end{corollary}

\begin{proof}
Let $g=(g_i)_{i=1}^n$ be a vector of independent standard real Gaussians and put $\beta=\E|g_1|^p$. Jensen's inequality gives
$$
 \E\norm{g}_p\le(\beta n)^{1/p},\qquad
 \E\norm{Wg}_2\le\Big(\sum_i w_i^2\Big)^{1/2}.
$$
For the lower estimate, Jensen's inequality for the norms applied to the vector $(|g_i|)_i$ gives $\E\norm{g}_p\ge\E|g_1|\,n^{1/p}$ and $\E\norm{Wg}_2\ge\E|g_1|(\sum_iw_i^2)^{1/2}$. Hence
$$
 \E\norm{g}_X\asymp_p n^{1/p}+\Big(\sum_iw_i^2\Big)^{1/2}.
$$
Let $\theta=g/\norm{g}_2$ and let $\mu$ be normalized surface measure on the unit sphere of $\R^n$. The direction $\theta$ and radius $\norm{g}_2$ are independent, and $\E\norm{g}_2\asymp\sqrt n$. Thus
$$
 \E\norm{g}_X=\E\norm{g}_2\int_{S^{n-1}}\norm{\theta}_X\,d\mu(\theta).
$$
The bounds $n^{-\alpha}\norm{x}_2\le\norm{x}_X\le\norm{x}_2$ imply that the ratio of the norm comparison constants is at most $n^\alpha\le\sqrt n$. Applying the Euclidean section theorem \cite[Theorem~2.6 and (2.8)]{FLM} with this Euclidean norm and distortion two gives
$$
 r\gtrsim n\left(\int_{S^{n-1}}\norm{\theta}_X\,d\mu(\theta)\right)^2
 \asymp(\E\norm{g}_X)^2.
$$

For the reverse inequality we use the row estimate of Johnson and Schechtman \cite[proof of Proposition~1]{JS} with the individual weights. Let $S:\R^r\to\R^n$ satisfy $\norm{u}_2\le\norm{Su}_X\le2\norm{u}_2$. Each row $s_i$ of $S$ has Euclidean norm at most two, since $|(Su)_i|\le\norm{Su}_X$. Let $h$ be a standard Gaussian vector in $\R^r$. Each $(Sh)_i$ has the distribution of $\norm{s_i}_2 g_1$, so
\[
 \E\norm{Sh}_p^p=\beta\sum_i\norm{s_i}_2^p,\qquad
 \E\norm{WSh}_2^2=\sum_i w_i^2\norm{s_i}_2^2.
\]
Since $\norm{h}_2\ge r^{-1/2}\sum_{i=1}^r|h_i|$, Jensen's inequality gives
\begin{align*}
 c\sqrt r\le\E\norm{h}_2\le\E\norm{Sh}_X
 &\le\Big(\beta\sum_i\norm{s_i}_2^p\Big)^{1/p}
 +\Big(\sum_iw_i^2\norm{s_i}_2^2\Big)^{1/2}\\
 &\lesssim_p n^{1/p}+\Big(\sum_iw_i^2\Big)^{1/2}.
\end{align*}
Squaring proves the reverse estimate for $r$. If $X$ embeds into $\ell_p^N$ with distortion two, composition with $S$ gives an embedding of $\ell_2^r$ into $\ell_p^N$ with distortion at most four. The upper bound of \cite{BDGJN} for Euclidean sections of $\ell_p^N$ (see also \cite[(2.10) and Example~3.1(ii)]{FLM}) then gives $r\lesssim_p N^{2/p}$, and hence $r^q\lesssim_p N$.

For $1\le k<n$ we have $kw_{k+1}^2\le\sum_i w_i^2\lesssim_p r$. Hence, using $(p'-1)(p-1)=1$,
$$
 \Big(\sum_{i>k}w_i^{2p'}\Big)^{p-1}
 \le\Big(w_{k+1}^{2(p'-1)}\sum_{i>k}w_i^2\Big)^{p-1}
 \le w_{k+1}^2\Big(\sum_i w_i^2\Big)^{p-1}\lesssim_p r^p/k.
$$
Put $k=\min\{n,\lceil r^{2p/(p+2)}\rceil\}$. If $k<n$, then $k^q\lesssim_p r^{p^2/(p+2)}$ and $r^p/k\le r^{p^2/(p+2)}$; if $k=n$, the tail vanishes and the same bound for $k^q$ holds. As $n\lesssim_p r^q\le r^{p^2/(p+2)}$, Theorem~\ref{thm:weights} gives $m(X,2)\lesssim_p r^{p^2/(p+2)}$. Independently, $k=n$ gives $m(X,2)\lesssim_p n^q$.

Fix $n^{2/p}\le r_0\le n$. For the lower extreme take $d=\lceil r_0\rceil$ unit weights and the remaining weights zero. Then $\sum_iw_i^2=d\asymp r_0$ and $r\asymp_p r_0$. Taking $k=d$ in the definition of $F_2$ gives $F_2\lesssim_p n+d^q\lesssim_p r_0^q$.

For the upper extreme put $l=\min\{n,\lceil r_0^{2p/(p+2)}\rceil\}$ and take $w_i^2=r_0/l$ for $i\le l$ and zero otherwise. Since $2p/(p+2)>1$ and $r_0\ge1$, $r_0\le l$ and all weights belong to $[0,1]$. Again $r\asymp_p r_0$, now because $\sum_i w_i^2=r_0$. Restricting to the first $l$ coordinates and using Theorem~\ref{thm:weights} and \eqref{sym} gives
$$
 m(X,2)\gtrsim_p\min\{l^q,(r_0/l)^p l^{p-1}\}
 =\min\{l^q,r_0^p/l\}.
$$
Since $l\le2r_0^{2p/(p+2)}$, $l^{q+1}\lesssim_p r_0^p$, and this minimum is comparable to $l^q$. Finally $l^q\asymp_p\min\{n^q,r_0^{p^2/(p+2)}\}$.
\end{proof}

The classification of Johnson, Maurey, Schechtman and Tzafriri \cite{JMST} allows us to extend these estimates to subspaces of $L_p$ with symmetric bases. A basis $(e_i)_{i=1}^n$ of a real normed space $E$ is normalized and $K$-symmetric if $\norm{e_i}_E=1$ for each $i$ and every signed permutation of the basis defines an operator $E\to E$ of norm at most $K$.

\begin{corollary}\label{cor:symmetric}
Let $E$ be an $n$-dimensional subspace of real $L_p$ with a normalized $K$-symmetric basis and put $k=k(E)$. For $D\ge D_{p,K}$,
\begin{equation}\label{eq:symmetric}
 m(E,D)\asymp_{p,K} n+\min\left\{\frac{n^{p/2}}{D^p},\frac{k^p}{nD^{2p}}\right\}.
\end{equation}
The lower bound holds for every $D\ge1$.
\end{corollary}
\begin{proof}
By the finite-dimensional symmetric-basis classification of Johnson, Maurey, Schechtman and Tzafriri \cite{JMST} (see also \cite[p.~12]{NS}), $E$ is isomorphic, with distortion bounded only in terms of $p$ and $K$, to $\R^n$ with the norm
\[
 \left(\norm{x}_p^p+\omega^p\norm{x}_2^p\right)^{1/p}
\]
for some $\omega\ge0$. This norm is within a factor $2^{1/p}$ of $\max\{\norm{x}_p,\omega\norm{x}_2\}$. If $\omega\le1$, take $w=\omega$; if $\omega>1$, the latter norm is $\omega\norm{x}_2$, so we take $w=1$. In either case there is an isomorphism $U:E\to X=X_{p,w}^n(\R)$ of distortion at most $L=L(p,K)$. Since $n^{-\alpha}\norm{x}_2\le\norm{x}_p$, we may assume $w\ge n^{-\alpha}$ by replacing $w$ by $\max\{w,n^{-\alpha}\}$ without changing the norm.

If $\ell_2^j$ embeds into either $E$ or $X$ with distortion two, composition with $U$ or $U^{-1}$ gives an embedding into the other space with distortion at most $2L$. By \cite[(2.10)]{FLM}, its range contains a section of dimension at least $c(L)j$ with distortion at most two. Hence $k\asymp_{p,K} k(X)$. Since $w\ge n^{-\alpha}$, we have $nw^2\ge n^{2/p}$, so Corollary~\ref{geom} gives $k(X)\asymp_p nw^2$. It follows that
\[
 w^{2p}n^{p-1}=\frac{(w^2n)^p}{n}\asymp_{p,K}\frac{k^p}{n}.
\]
For $D\ge1$, composing any embedding of $E$ into $\ell_p^N$ with $U^{-1}$ gives $m(X,LD)\le m(E,D)$. For $D\ge L$, composition in the other direction gives $m(E,D)\le m(X,D/L)$. Theorem~\ref{thm:weights} gives $m(E,D)\gtrsim_p F_{LD}$ for $D\ge1$ and $m(E,D)\lesssim_p F_{D/L}$ for $D\ge2L$. Since
\[
 F_{LD}\ge L^{-2p}F_D,\qquad F_{D/L}\le L^{2p}F_D\quad(D\ge L),
\]
substituting $w^{2p}n^{p-1}\asymp_{p,K} k^p/n$ in \eqref{sym} gives \eqref{eq:symmetric} with $D_{p,K}=2L$.
\end{proof}

\smallskip
\noindent\textit{Funding.} CNPq research productivity fellowship 305807/2025-0 (D. M. Pellegrino). Grayce B. Kerr Chair funds at Oklahoma State University; DARPA Agreement HR0011262E029 (E. V. Teixeira).

\smallskip

\noindent\textit{Declaration of AI use.} We guided the investigation at every stage, using ChatGPT (OpenAI) to stress-test intermediate arguments, probe the limits of our methods, and assist in developing the proofs for arbitrary weights and critical distortion.

The present version differs substantially from the first version of this paper. In revising the manuscript, we sought more elementary arguments and simpler proofs, particularly for the combinatorial estimates underlying Theorem A. A closer study of the original proofs revealed which features of the partition argument were essential and which merely reflected the symmetry of the weights.

We treated all suggestions as provisional and take full responsibility for the results, their proofs and their presentation.

\smallskip
\begin{samepage}
\noindent\textit{Formal verification.} Theorems A and B and all four corollaries, including the sharpness assertions, have been formalized in Lean 4.19. The classical results used as explicit hypotheses are Rosenthal's inequality for independent centered random variables \cite{Ros}, the classification of finite-dimensional subspaces of $L_p$ with symmetric bases by Johnson, Maurey, Schechtman and Tzafriri \cite{JMST}, and the distortion-reduction theorem of Figiel, Lindenstrauss and Milman \cite[(2.10)]{FLM}. The Lean source files, verification logs and instructions for reproduction are publicly available at \url{https://github.com/dmpellegrino/PeTe/tree/main/Rosenthal-Lean/Revised30}.
\par\end{samepage}

\smallskip
\noindent\textit{Competing interests.} We have no competing interests to declare.

\smallskip
\noindent\textit{Data availability.} No datasets were generated or analyzed in this study.

\end{document}